\documentclass[reqno, 12pt]{amsart}
\usepackage{dsfont}
\usepackage{amssymb}
\usepackage{mathrsfs}
\usepackage{enumitem}
\usepackage{comment}
\usepackage[backend=biber, style=alphabetic, url=false]{biblatex}
\usepackage[pdfstartview=FitH, pdfborder={0 0 0}, colorlinks=true, citecolor=blue, linkcolor=blue]{hyperref}
\usepackage{aliascnt}

\theoremstyle{plain}
\newtheorem{theorem}{Theorem}[section]

\newaliascnt{conjecture}{theorem}

\aliascntresetthe{conjecture}

\newaliascnt{corollary}{theorem}
\newtheorem{corollary}[corollary]{Corollary}
\aliascntresetthe{corollary}

\newaliascnt{lemma}{theorem}
\newtheorem{lemma}[lemma]{Lemma}
\aliascntresetthe{lemma}

\newaliascnt{fact}{theorem}

\aliascntresetthe{fact}

\newaliascnt{claim}{theorem}

\aliascntresetthe{claim}

\newaliascnt{proposition}{theorem}
\newtheorem{proposition}[proposition]{Proposition}
\aliascntresetthe{proposition}

\theoremstyle{definition}

\newaliascnt{definition}{theorem}

\aliascntresetthe{definition}

\newaliascnt{example}{theorem}

\aliascntresetthe{example}

\theoremstyle{remark}

\newaliascnt{remark}{theorem}
\newtheorem{remark}[remark]{Remark}
\aliascntresetthe{remark}

\numberwithin{equation}{section}

\newcommand{\K}{\mathcal K}
\newcommand{\R}{\mathbb R}

\newcommand{\Ad}{\operatorname{Ad}}
\newcommand{\diag}{\operatorname{diag}}
\newcommand{\Id}{\mathrm I}
\newcommand{\tr}{^{\mathsf T}}
\newcommand{\ip}[2]{\langle #1,#2\rangle}

\newcommand{\pin}{\operatorname{pin}}
\newcommand{\sub}[1]{\par\medskip\noindent\textbf{#1.}\enspace}
\allowdisplaybreaks[2]
\hypersetup{pdftitle={Invariant metrics of positive sectional curvature on the families of cohomogeneity one manifolds Pk and Qk}, pdfauthor={Jian Ge, Chao Qian and Wilderich Tuschmann}}
\begin{document}
\title[Positive curvature on $P_k$ and $Q_k$]{Invariant metrics of positive sectional curvature on the families of cohomogeneity one manifolds $P_k$ and $Q_k$}

\author[J.~Ge]{Jian Ge}
\address[Ge]{School of Mathematical Sciences, Laboratory of Mathematics and Complex Systems, Beijing Normal University, Beijing 100875, P. R. China.}
\email{jge@bnu.edu.cn}
\thanks{JG is partially supported by the NSFC (No. 12371049) and the Fundamental Research Funds for the Central Universities.}

\author[C.~Qian]{Chao Qian}
\address[Qian]{School of Mathematics and Statistics, Beijing Institute of Technology, Beijing
100081, P.R. China}
\email{6120150035@bit.edu.cn}
\thanks{CQ is partially supported by the NSFC (No. 12371048).}

\author[Wilderich Tuschmann]{Wilderich Tuschmann}
\address[Tuschmann]{Karlsruhe Institute of Technology, Karlsruhe 76131, Germany}
\email{wilderich.tuschmann@kit.edu}

\subjclass[2020]{Primary 53C20; Secondary 53C21, 57S15}
\keywords{Positive curvature, cohomogeneity one, Cheeger deformation, pinching}
\begin{abstract}
	We construct $S^3\times S^3$-invariant metrics of positive sectional curvature on both families $\{P_k\}$ and $\{Q_k\}$ of cohomogeneity one seven-manifolds introduced by Grove, Wilking and Ziller. This proves a conjecture of Grove, Verdiani and Ziller. On the two normal disk bundles we use the lengths of Jacobi fields along a normal line to the Veronese surface and of a rotation field along a line in the Euclidean plane, respectively. The existence of metrics of positive sectional curvature on the two-connected manifolds $P_k$ answers Berger's Uniform Pinching Question in the negative and disproves as well Rong's homotopy group and dffeomorphism finiteness conjectures.
\end{abstract}

\maketitle

\section{Introduction}
Grove, Wilking and Ziller \cite{GWZ} introduced two infinite families of cohomogeneity one seven-manifolds $\{P_k\}$ and $\{Q_k\}$, described in detail below, as candidates for admitting invariant metrics of positive sectional curvature. Both singular orbits have codimension two, so Grove and Ziller's construction \cite{GZ} gives invariant metrics of nonnegative curvature on all of them.

The two families start with $P_1=S^7$ and the Aloff--Wallach space $Q_1=W^7_{1,1}$ with the actions in \cite{GWZ}.
Positive curvature on $P_2$ was obtained independently by Dearricott \cite{Dearricott} and by Grove, Verdiani and Ziller
\cite{GVZ}. The latter explicitly conjectured that all the manifolds $P_k$ and $Q_k$ admit invariant metrics of positive
sectional curvature \cite[p.~502]{GVZ}. We prove this conjecture by a common construction.

\begin{theorem}\label{thm:main}
	For every integer $k\ge1$, both $P_k$ and $Q_k$ carry smooth $S^3\times S^3$-invariant Riemannian metrics of positive sectional curvature.
\end{theorem}

In their classification of simply connected odd-dimensional
cohomogeneity one manifolds admitting invariant metrics of positive
sectional curvature, Grove, Wilking and Ziller \cite[Theorem~A]{GWZ}
obtained, in addition to the previously known examples, the two infinite
families of candidates $P_k$ and $Q_k$ and one exceptional candidate
$R^7$. Verdiani and Ziller \cite[Corollary to Theorem~C]{VZ}
subsequently showed that $R^7$ admits no metric of positive sectional
curvature invariant under the prescribed action. Thus
\autoref{thm:main} settles the remaining existence question in
the classification of Grove, Wilking and Ziller.

By \cite[Theorem C]{GWZ}, the $P_k$ are two-connected with  $\pi_3(P_k)=\mathbb Z/k\mathbb Z$, whereas
$H^2(Q_k;\mathbb Z)\cong\mathbb Z$ and
$H^4(Q_k;\mathbb Z)\cong\mathbb Z/(2k+1)\mathbb Z$.
In particular, both the families $\{P_k\}$ and $\{Q_k\}$ consist of manifolds of pairwise distinct homotopy type.

For a closed positively curved manifold $M$ define
\begin{equation*}
	\pin(M)=\sup_{\sec_g>0}\frac{\min\sec_g}{\max\sec_g},
\end{equation*}
where the extrema range over all tangent two-planes and the supremum
over all smooth positively curved metrics, with no symmetry assumed.

\begin{corollary}\label{cor:pinching}
	There are infinitely many homotopy types of closed, two-connected,
	positively curved seven-manifolds. Moreover, we have
	\begin{equation*}
		\lim_{k\to\infty}\pin(P_k)=0.
	\end{equation*}
\end{corollary}
\begin{proof}
	If infinitely many pinching constants of the $P_k$ were at least, say, $\epsilon>0$, we could rescale the metrics on
    those manifolds to have
	$\epsilon/2<\sec\le1$. Bonnet--Myers gives a common diameter bound.
	The finiteness theorem of Petrunin and Tuschmann \cite{PT} for simply
	connected closed manifolds with finite second homotopy group,
	bounded absolute curvature and bounded diameter gives a contradiction.
\end{proof}

As already observed by Grove, Wilking and Ziller
\cite[p.~37]{GWZ}, the existence of positively curved metrics on
the entire family $\{P_k\}$ has also strong implications for several finiteness conjectures and pinching questions.

\begin{remark}\label{rem:berger-rong}
	Since the groups $\pi_3(P_k)$ are pairwise nonisomorphic, the existence of positively curved metrics on all $P_k$
	contradicts Rong's finiteness conjectures for the higher homotopy groups
	and diffeomorphism types of two-connected manifolds
	\cite[Conjecture~4.6, parts (2) and (3)]{Rong}.
	The fact that $\pin(P_k)\to0$ also answers Berger's Uniform Pinching Question
	\cite[p.~81]{Berger} in the negative: in dimension $7$, there is no positive constant only depending on the dimension which could bound $\pin(M)$ from below independently of $M$.
\end{remark}

\subsection{How the construction works}
It is convenient to work on the manifolds $H_m$ introduced in
\cite{GWZ}. Their universal covers are
\begin{equation*}
	\widetilde H_{2k-1}=P_k,\qquad \widetilde H_{2k}=Q_k .
\end{equation*}
The $H_m$ have the same principal orbit and the same first disk
bundle. Only the circle which collapses at the other end varies
with $m$. In suitable coordinates the two circles have slopes $1$
and $p=1+2/m$ (see \autoref{sec:orbits}). The second circle rotates
two planes in the tangent space to the singular orbit. The difference
of their angular speeds is precisely the angular speed of its action
on the normal disk. This observation will allow us to couple the
two planes by a term linear in the normal coordinates.

Let $A$ denote the inverse of the orbit tensor along a normal geodesic.
If the circle generated by $U$ rotates the normal disk with angular
speed $\omega$, then $A$ has a singular term $U\otimes U/(\omega r)^2$
at distance $r$ from the singular orbit. At the second end we have
$\omega=2(p-1)$ in the normalization of \eqref{eq:speeds}.
As the slopes approach one another, the coefficient of $1/r^2$
therefore grows quadratically with $m$.

We prescribe $A$ on each disk bundle starting from the geometry of
the singular orbit. Over a projective plane in the first singular
orbit the normal disk bundle is that of the Veronese surface in the
four-sphere. We realize this surface in Euclidean five-space.
Two Jacobi fields along a normal line have half-lengths $r=1\pm t$.
The functions $r^{-2}$ and $r^2$ are strictly convex and their
derivatives have opposite signs. These are just the properties we
need on the coordinate two-tori swept out along the normal geodesic.
The coefficient of the square term is proportional to $(p-1)^2/p$.

For the second disk take the line $(a,s)$ in the Euclidean plane.
The rotation field along this line has length $\rho=\sqrt{a^2+s^2}$.
The two functions $\rho+s$ and $\rho-s$ have constant product.
Their half-sum is even and their half-difference is the distance
coordinate $s$, as required by the normal action. We use a power
of $\rho$ to vary the coefficient of the pole from its prescribed
value at the center to the value on the common boundary. The same radius $4/17$
works for every $m\ge3$. The two disk bundles meet along a single
principal orbit, where the jump of $A'$ is positive definite.

Cheeger deformation adds a constant multiple of the identity to $A$.
It reduces the curvature question to a calculation for commuting
Lie algebra elements. When they are independent we can take one
in each simple ideal. On the first disk we obtain a lower bound
in terms of the angle between their coordinate vectors. Reflection
reduces the determinant calculation to two polynomial inequalities.
On the second disk two equal blocks give a rotational symmetry.
An identity between projected areas allows us to complete the square,
and concavity reduces the remaining estimate to two endpoint
inequalities. We give the calculations in the appendices.

At the two singular orbits we work directly on the normal disks.
The extra term in the curvature criterion accounts for the vertical
bracket in the disk quotient. Thus we can use the same curvature
formula at the centers and on the regular part. Finally we smooth
the metric near the common principal orbit.

\section{The group diagram and invariant metrics}\label{sec:orbits}
Let $G=SO(3)\times SO(3)$ and let $R_i(\theta)$ denote rotation
about the $i$-th coordinate axis through the angle $\theta$. Denote
by $H$ the diagonal copy of the group consisting of the identity and
the three coordinate half-turns. We use the description of $H_m$ in
\cite[Introduction and Theorem~12.3]{GWZ}. Interchanging the two factors and choosing
the coordinate axes suitably, we have
\begin{equation*}
	\begin{aligned}
		\gamma_-(\theta)&=(R_1(\theta),R_1(\theta)),\\
		\gamma_+(\theta)&=(R_2((m+2)\theta),R_2(m\theta)),\\
		K_\pm&=\gamma_\pm(\R)H,\qquad
		H_m=G\times_{K_-}D^2\ \cup_{G/H}\ G\times_{K_+}D^2 .
	\end{aligned}
\end{equation*}
Each $K_\pm$ acts on its disk with unit circle $K_\pm/H$. The
boundaries are identified by the identity on $G/H$, with the reference
rays fixed by $H$.

For clarity we describe the two coverings of \cite{GWZ} in these
coordinates. Lift the diagram to the unit quaternions
$S^3\times S^3$. The inverse image of $H$ is
\begin{equation*}
	\widehat H=\{(q,\pm q):q\in\{\pm1,\pm\mathbf i,\pm\mathbf j,\pm\mathbf k\}\}.
\end{equation*}
Putting $v=\theta/2$, the two lifted one-parameter groups are
$(e^{\mathbf i v},e^{\mathbf i v})$ and
$(e^{(m+2)\mathbf j v},e^{m\mathbf j v})$. Their intersections with
$\widehat H$ are obtained at $v\in(\pi/2)\mathbb Z$ and generate
\begin{equation*}
	F=\begin{cases}
	\langle(\mathbf i,\mathbf i),(\mathbf j,-\mathbf j)\rangle,&m=2k-1,\\
	\langle(\mathbf i,\mathbf i),((-1)^{k+1},(-1)^k)\rangle,&m=2k .
	\end{cases}
\end{equation*}
In either case $F$ has index two in $\widehat H$. For either lifted
circle $C$ we have $C\cap F=C\cap\widehat H$. Thus
$CF/F\to C\widehat H/\widehat H$ is a diffeomorphism of normal
circles and $CF$ has index two in $C\widehat H$. The double cover
of the principal orbit therefore extends over the two disk bundles
without branching along the singular orbits. The fundamental
group of the lifted principal orbit is $F$. The two normal circles
represent generators of $F$, and each bounds a disk. Thus the
cover is simply connected by van Kampen's theorem.

For odd $m$, conjugation by $\mathbf i$ in the second factor takes
$F$ to the diagonal quaternion group. The second circle then has
weights $(2k+1,1-2k)$. This is the diagram of $P_k$ in \cite[(1.1)]{GVZ}.
For even $m$, $F=\{(\pm1,\pm1),(\pm\mathbf i,\pm\mathbf i)\}$ with independent
signs, and the primitive weights of the second circle are $(k+1,k)$.
This is the diagram of $Q_k$ up to interchanging the factors
\cite[Table A]{GWZ}. In both cases the same change of coordinates
is made on the two disk bundles. The effective groups on the covers
are $SO(4)$ and $SO(3)\times SO(3)$, respectively.

It therefore suffices to construct $G$-invariant metrics on $H_m$
for $m\ge3$, since $P_1$ and $Q_1$ are the known examples recalled
in the introduction.

Choose orthonormal bases $e_1,e_2,e_3$ in the two simple ideals
so that $\exp(te_i)=R_i(2t)$. In either ideal the bracket is twice
the vector product. We write $\langle\, ,\,\rangle$ for the resulting
bi-invariant inner product. Set
\begin{equation*}
	p=1+\frac2m,\qquad u=\frac{p-1}{p+1}=\frac1{m+1},\qquad
	\eta=\frac{(p-1)^2}{p}=\frac{4u^2}{1-u^2}.
\end{equation*}
Thus $0<u\le1/4$ and $0<\eta\le4/15$. Normalize each generator
so that its second component has unit length. The generators and
their angular speeds on the normal disks are
\begin{equation}\label{eq:speeds}
	U_-=(e_1,e_1),\quad\omega_-=4,\qquad
	U_+=(pe_2,e_2),\quad\omega_+=2(p-1).
\end{equation}
Indeed, $\gamma_\pm(\theta)\in H$ precisely when $\theta\in\pi\mathbb Z$.
For $\gamma_+$ the two angles have to agree modulo $2\pi$, and
when they do, both rotations are the identity or both are half-turns.
Thus the angle on either disk can be taken to be $2\theta$.
Since $\gamma_-'(0)=U_-/2$ and $\gamma_+'(0)=mU_+/2$, this gives
\eqref{eq:speeds} also for even $m$, when the parametrization of the
second circle is not primitive.
In particular the parameters $(p,u)$ on $P_k$ and $Q_k$ are,
respectively,
\begin{equation*}
	\left(\frac{2k+1}{2k-1},\frac1{2k}\right),\qquad
	\left(\frac{k+1}{k},\frac1{2k+1}\right).
\end{equation*}

\subsection{The orbit tensor}

Consider the cover $(0,T_m)\times G$ of the regular part. Along the
normal geodesic $(t,1)$ the orbit tensor $P$ is defined by
$g(X^*,Y^*)=\ip{PX}{Y}$, where $X^*,Y^*$ are the action fields of
$X,Y$. With $A=P^{-1}$ we use left translations to write
\begin{equation}\label{eq:orbit}
	g=dt^2+\ip{A^{-1}\cdot}{\cdot},\qquad
	A=\Lambda\Id+S,\qquad
	S=\bigoplus_{i=1}^3 S_i,\quad
	S_i=\begin{pmatrix}a_i&c_i\\c_i&b_i\end{pmatrix}.
\end{equation}
Each block pairs the two copies of $e_i$. The adjoint actions of $H$
on the two ideals are simultaneous sign changes, so the metric descends
to $G/H$. The length $T_m$ will be fixed in \autoref{sec:profiles}.

\subsection{The disk condition}
Let $r$ be distance to the relevant endpoint and write $K,U,\omega$
for the corresponding data. We require on the reference ray
\begin{equation}\label{eq:disk}
	S=\frac{U\otimes U}{\omega^2 r^2}+B,\qquad
	B(hz)=\Ad_h B(z)\Ad_h^{-1}\quad(h\in K),
\end{equation}
where $B$ extends smoothly as a symmetric operator field on the normal
disk. To see that this suffices for smoothness, give $D^2$ its Euclidean
metric and make it orthogonal to the $G$ factor in $G\times D^2$.
On $G\times\{z\}$ take the left-invariant metric determined by
$\ip{(\Lambda\Id+B(z))^{-1}\cdot}{\cdot}$. The free right action
$(g,z)\cdot h=(gh,h^{-1}z)$ is isometric. At $(1,z)$ with $z\ne0$,
the unit angular vector projects to the action field of
$\pm U/(\omega r)$. The quotient map pushes the cometric on
$G\times D^2$ forward to the cometric on the quotient. Thus the
angular direction contributes exactly the singular term in
\eqref{eq:disk}. The radial direction has unit length and is
orthogonal to the orbits. For each fixed $m$, boundedness of $B$
on both disks and compactness away from the ends allow us to choose
a single sufficiently large $\Lambda$.

\section{Cheeger deformation and curvature}\label{sec:criterion}

Under Cheeger deformation, $A$ is replaced by $A+\lambda\Id$.
We first determine which planes still have to be tested when
$\lambda$ is large. At a singular orbit the infinitesimal isotropy
further restricts the choice of planes.

\subsection{The curvature criterion}

For now let a compact Lie group $G$ act isometrically on a compact
$C^2$ Riemannian manifold $(M,g)$, possibly with invariant boundary.
Use a bi-invariant inner product $\langle\, ,\,\rangle$ on its Lie algebra
$\operatorname{Lie}(G)$. At a point $p$ let $\xi Z=Z^*(p)$ denote the infinitesimal
action and put $P=\xi^*\xi$. Its restriction to $(\ker P)^\perp$
is the orbit tensor. Write $P^\dagger$ for the inverse on this
subspace, extended by zero. For $V,W\in T_pM$ put
\begin{equation*}
	x=\xi^*V,\qquad y=\xi^*W,\qquad
	\ip{Q(V,W)}{Z}=2g(\nabla_V Z^*,W).
\end{equation*}
The Killing equation implies that $Q$ is alternating. With
$R(V,W)=[\nabla_V,\nabla_W]-\nabla_{[V,W]}$, write
$K_g(V,W)=g(R(V,W)W,V)$ and set
\begin{equation*}
	\K_g(V,W)=4K_g(V,W)+3\ip{P^\dagger Q(V,W)}{Q(V,W)} .
\end{equation*}
We omit the arguments of $Q$ and the subscript of $\K$ when clear.

\begin{lemma}\label{lem:cheeger}
	The Cheeger deformations of $g$ have positive sectional curvature for
	all sufficiently large parameters if and only if at every point,
	for all independent $V,W$ with $[x,y]=0$ and $Q\perp\ker P$,
	\begin{equation}\label{eq:cheeger}
		\K_g(V,W)>0.
	\end{equation}
	The same statement holds up to the boundary using one-sided jets.
\end{lemma}

\begin{proof}
	For $\lambda>0$ give $M\times G$ the product metric with group factor
	$\lambda^{-1}\langle\, ,\,\rangle$. The projection $(p,h)\mapsto h^{-1}p$
	is the quotient by the free diagonal action and induces the Cheeger
	metric $g_\lambda$ \cite{Cheeger}. At $(p,1)$ the horizontal vectors
	$(V,-\lambda x)$ and $(W,-\lambda y)$ project to $L_\lambda V$ and
	$L_\lambda W$, where $L_\lambda=\Id+\lambda\xi\xi^*$ is invertible.
	O'Neill's formula \cite{ONeill} gives
	\begin{equation}\label{eq:cheegerformula}
		\begin{split}
		4K_{g_\lambda}(L_\lambda V,L_\lambda W)
		={}&4K_g(V,W)+\lambda^3|[x,y]|^2\\
		&+3\ip{(P+\lambda^{-1}\Id)^{-1}(Q+\lambda[x,y])}
		{Q+\lambda[x,y]} .
		\end{split}
	\end{equation}
	Indeed, the vertical fields $(Z^*,Z^R)$, with $Z^R$ right invariant,
	have Gram operator $P+\lambda^{-1}\Id$. For horizontal extensions of
	the lifted vectors, the pairing of their bracket with this vertical
	field is $-\ip{Q+\lambda[x,y]}{Z}$. This follows by differentiating
	orthogonality twice, once in each order, and using
	$\nabla^G_{-\lambda x} Z^R=\lambda[x,Z]/2$ at the identity. The
	vertical bracket has squared norm given by the last inner product
	in \eqref{eq:cheegerformula}. All these identities extend to the boundary
	by continuity at each fixed $\lambda$.

	Write $B=[x,y]$. For a fixed pair $V,W$ the derivative of
	\eqref{eq:cheegerformula} with respect to $\lambda$ is
	\begin{equation*}
		3\left|\lambda B+
		(\Id+\lambda P)^{-1}(Q+\lambda B)\right|^2 .
	\end{equation*}
	Thus the numerator is nondecreasing. Its limit is infinite if
	$B\ne0$ or $Q\not\perp\ker P$, and equals $\K_g(V,W)$ otherwise.
	The open sets on which the numerator is positive increase with
	$\lambda$. They cover the compact bundle of $g$-orthonormal
	two-frames exactly when \eqref{eq:cheeger} holds. A finite
	subcover proves the assertion since $L_\lambda$ is invertible.
\end{proof}

Pairing the horizontal lift $(V,-\lambda x)$ with $(\xi Z,0)$ gives
\begin{equation*}
	g_\lambda(L_\lambda V,Z^*)=g(V,Z^*)=\ip{x}{Z}.
\end{equation*}
On a principal orbit of $H_m$, if $V=\xi X$, then $x=PX$ and
$L_\lambda V=\xi(X+\lambda x)$. Thus the deformation replaces
$P^{-1}$ by $P^{-1}+\lambda\Id$ and leaves the radial direction
unchanged. In \eqref{eq:orbit} this simply adds $\lambda$ to $\Lambda$.

\subsection{Curvature on the orbit interval and the normal disks}
We shall use the formula below with a one-dimensional base on the
regular part and a two-dimensional base at the center of each disk.
On $G\times\Omega$, $\Omega\subset\R^d$, give the group
directions the left-invariant metric $P=A^{-1}$, orthogonal to
the Euclidean base. At $(1,z)$ write
\begin{equation*}
	V=(X,n),\quad W=(Y,q),\quad X=Ax,\quad Y=Ay,\quad
	\ell_i=n_i y-q_i x.
\end{equation*}
Keep $x,y,n,q$ constant and extend by left translation. Subscripts
denote partial derivatives on the base. Put $E=[X,Y]$,
$D=[x,Y]+[X,y]$ and $B=[V,W]=E+\sum_i A_i\ell_i$.

\begin{lemma}\label{lem:formula}
	For the left action of $G$ we have
	\begin{equation}\label{eq:multibase}
		\begin{aligned}
		\K={}&O+\sum_i\big(\ip{A_i x}{y}^2-\ip{A_i x}{x}\ip{A_i y}{y}\big)\\
		&+4\sum_i\ip{E_i-A_iD}{\ell_i}
		+2\sum_{i,j}\ip{A_{ij}\ell_i}{\ell_j},\\
		O={}&4\big(\ip{AD-E}{D}-\ip{A[x,Y]}{[X,y]}
		-\ip{A[X,x]}{[Y,y]}\big).
		\end{aligned}
	\end{equation}
\end{lemma}
\begin{proof}
	The one-form dual to $Z^*$ evaluates on $W$ as
	$\ip{y}{\Ad_{h^{-1}}Z}$ at $(h,z)$. Its exterior derivative on $V,W$
	gives $Q=D-PB$. Since $W$ commutes with the action fields, setting
	$Z=B$ at the point in question gives $2g(\nabla_BW,V)=-\ip{Q}{B}$.
	Koszul's formula yields
	\begin{equation*}
		2\nabla_V W=B+A([X,y]-[x,Y])+\sum_i\ip{A_i x}{y}\partial_i .
	\end{equation*}
	In particular $g(\nabla_WW,V)=\ip{E}{y}+\ip{A_n y}{y}/2$ and
	$g(\nabla_VW,V)=\ip{E}{x}-\ip{A_q x}{x}/2+\ip{A_n x}{y}$,
	where $A_n,A_q$ denote directional derivatives. Thus
	\begin{equation*}
		Vg(\nabla_WW,V)-Wg(\nabla_VW,V)
		=\sum_i\ip{E_i}{\ell_i}+\tfrac12\sum_{i,j}\ip{A_{ij}\ell_i}{\ell_j}.
	\end{equation*}
	In $4K_g$ the remaining terms are
	$4g(\nabla_VW,\nabla_WV)-4g(\nabla_VV,\nabla_WW)-4g(\nabla_BW,V)$.
	Their normal products give the first sum in \eqref{eq:multibase}.
	In the group products the terms involving $B$ are
	$-3\ip{PB}{B}+2\ip{B}{D}$. Adding $3\ip{AQ}{Q}$ changes these to
	$3\ip{AD}{D}-4\ip{B}{D}$. The other two group products give
	\begin{equation*}
		\ip{AD}{D}-4\ip{A[x,Y]}{[X,y]}-4\ip{A[X,x]}{[Y,y]} .
	\end{equation*}
	Substitution of $B=E+\sum_i A_i\ell_i$ proves the formula.
\end{proof}

Along the regular geodesic let $T=\partial_t$ and take
$V=X+\beta T$, $W=Y-\alpha T$. With $\ell=\alpha x+\beta y$
and primes denoting derivatives in $t$ this becomes
\begin{equation}\label{eq:reg}
	\K=O+\ip{A'x}{y}^2-\ip{A'x}{x}\ip{A'y}{y}
	+4\ip{E'-A'D}{\ell}+2\ip{A''\ell}{\ell}.
\end{equation}

\subsection{The commuting case}
When $[x,y]\ne0$ the term $\lambda^3|[x,y]|^2$ in
\eqref{eq:cheegerformula} gives positivity for large $\lambda$.
On a principal orbit of $H_m$ we have $\ker P=0$. Thus it remains
to check $\K>0$ for linearly independent $V,W$ with $[x,y]=0$.

At a regular point $\ker\xi^*=\R T$. Thus $x,y$ are linearly dependent
precisely when the plane spanned by $V,W$ contains $T$. In this case
we may take $V=T$ and $W=Ay$. Then \eqref{eq:reg} gives
$\K=2\ip{S''y}{y}$.

Suppose now that $x,y$ are linearly independent. The projection of
$\operatorname{span}\{x,y\}$ onto either simple ideal has dimension
at most one, since commuting vectors in $\mathfrak{so}(3)$ are
collinear. Hence this span is the direct sum of two lines. After a
change of basis in the plane spanned by $V,W$, we may assume that
$x$ lies in the first ideal and $y$ in the second.

For this choice of basis we may replace $A$ by $S$ in \eqref{eq:reg}.
Indeed, adding constant multiples $a,b$ of the identity on the two
ideals adds $a[x,Y]+b[X,y]$ to both $AD$ and $E$. The change in $E'$
is perpendicular to $\ell$. In the two remaining products in $O$
the brackets are unchanged and lie in distinct ideals.

Thus on the regular part it suffices to check $S''>0$ and to prove
$\K>0$ for nonzero $x,y$ in the first and second ideals, respectively,
with arbitrary radial components.

\section{Construction of the metric}\label{sec:profiles}
We construct $S$ on the two disk bundles, meeting at $T_0=3/4$.
It is continuous on $(0,T_m)$ and smooth on either side of $T_0$.
Write $[S']=S'_+-S'_-$ for the right derivative minus the left
derivative at $T_0$.

\subsection{The coordinate two-tori}
Fix an axis $e_i$ and consider the two-torus generated by $(e_i,0)$
and $(0,e_i)$. On each smooth piece of the cover $(0,T_m)\times G$,
the product of this torus with the radial interval is totally geodesic.
Indeed, the blocks in \eqref{eq:orbit} are invariant under simultaneous
conjugation by a half-turn about $e_i$, and this product is a component
of the fixed point set.

For a two-plane tangent to this submanifold and not containing $T$,
we may take $x=(e_i,0)$ and $y=(0,e_i)$. All brackets vanish in
\eqref{eq:reg}. Thus
\begin{equation}\label{eq:torus}
	\K=-\det S_i'+2\ip{S_i''(\alpha,\beta)}{(\alpha,\beta)} .
\end{equation}
For planes containing $T$ we need $S_i''>0$. Hence $\K>0$ on every
two-plane tangent to this submanifold if and only if $S_i''>0$ and
$\det S_i'<0$. Both inequalities are preserved under congruence by
a fixed invertible matrix.

For the transverse axes $i=2,3$ put
$w=(\sqrt p,1/\sqrt p)\tr$ and $D=\diag(\sqrt p,1/\sqrt p)$.
We use the slope of the second circle in
\eqref{eq:speeds} on both axes, which are exchanged at the first end.
For any multiple of $ww\tr$ the second derivative vanishes on
$w^\perp$. We therefore take
\begin{equation*}
	S_i=dww\tr+hD^2,\qquad
	D^{-1}S_iD^{-1}=\begin{pmatrix} d+h&d\\ d&d+h\end{pmatrix}.
\end{equation*}
The sum and difference directions have coefficients $2d+h$ and $h$.
We need both to be strictly convex and their derivatives to have
opposite signs. For a positive affine function $r$ of $t$ with
$|r'|=1$, the functions $r^{-2}$ and $r^2$ are strictly convex and
their derivatives have opposite signs. The latter is also even at
$r=0$. We take
\begin{equation*}
	d=r^{-2}-1/4,\qquad h=\lambda(r^2-1).
\end{equation*}
Now $(2d+h)''=12r^{-4}+2\lambda$ and $h''=2\lambda$.
Since $\det D=1$,
\begin{equation}\label{eq:transverse}
	-\det S_i'=-h'(2d'+h')=\frac{4\lambda}{r^2}(2-\lambda r^4).
\end{equation}
Both conditions hold when $0<\lambda r^4<2$. Adding the same
constant to $h$ on all three axes leaves \eqref{eq:reg} unchanged
when $x$ and $y$ lie in distinct ideals. We choose $\lambda$ below
to accommodate the mixed planes and the gluing at the other end.

\subsection{The first disk bundle}
In the diagonal $SO(3)$ the group $K_-$ is the stabilizer of
the line $\R e_1$. Hence the first disk bundle contains
$\Delta SO(3)\times_{K_-}D^2$ with zero section $\R P^2$.
Rotation about $e_1$ through $\theta$ rotates the normal
disk through $2\theta$. This is the normal representation of the
Veronese surface in the four-sphere. We recall how its geometry
suggests the two radii used below.

Let $SO(3)$ act by conjugation on the Euclidean space of traceless symmetric
$3\times3$ matrices, with the Frobenius norm. Take the point and unit normal
\begin{equation*}
	Q_0=\frac{\diag(-2,1,1)}{3\sqrt2},\qquad
	N_0=\frac{\diag(0,1,-1)}{\sqrt2}.
\end{equation*}
The orbit of $Q_0$ is a scaled Veronese projective plane. Let $E_i$ generate
rotation about $e_i$ at unit speed. The Euclidean Jacobi fields
$[2E_i,Q_0+tN_0]$ have lengths
\begin{equation*}
	4t,\qquad 2(1-t),\qquad 2(1+t),\qquad 0<t<1 .
\end{equation*}
Indeed the norm is $2\sqrt2$ times the absolute difference of the other
two eigenvalues. Retain the speed four of the collapsing field, and use the
half-lengths $1\mp t$ of the transverse fields. This relative scaling is a choice.
In the diagonal plane, the lengths equal four times the distances to the
three walls where two eigenvalues coincide.

Put $r_2=1-t$ and $r_3=1+t$. Interchanging the two ideals replaces
$p$ by $1/p$. For the size of the correction we use
$\eta=p+p^{-1}-2$, which is symmetric and vanishes when the slopes
agree. Take $\lambda=\tau\eta$ with $\tau=3/16$. For $i=2,3$ write
\begin{equation*}
	d_i=r_i^{-2}-1/4,\qquad \phi_i=\tau(r_i^2-1).
\end{equation*}
Here $0<\lambda\le1/20$ and $r_i\le7/4$, so that
$\lambda r_i^4<1/2$. The two blocks are exchanged by reflection
at $t=0$. At $T_0$ we want the first block to meet the third one
to first order. We also have to retain the pole of the first circle.

For each entry $q$ we take its first-order Taylor polynomial in
$t^2$ at $T_0^2$, namely
$\mathcal T q=q(T_0)+(t^2-T_0^2)q'(T_0)/(2T_0)$.
To restore the pole without changing the value or first derivative
at $T_0$, we add the Taylor remainder of $1/(16t^2)$. Thus
\begin{equation*}
	\begin{aligned}
		d_1&=\mathcal T d_3=\frac{15}{196}+\frac{256}{1029}(9/16-t^2),&
		\phi_1&=\mathcal T\phi_3=\frac9{64}+\frac7{16}t^2,\\
		F_1&=(1-\mathcal T)\frac1{16t^2}
		=\frac1{16}\left(\frac1t-\frac{t}{T_0^2}\right)^2,& F_2&=F_3=0 .
	\end{aligned}
\end{equation*}
Set $c_i=F_i+d_i$. Then $c_1,c_3$ agree to first order at $T_0$.
With $\delta=(1,1)\tr$ the three blocks are
\begin{equation}\label{eq:law}
	S_i=F_i\delta\delta\tr+d_iww\tr+\eta\phi_i\diag(p,1/p).
\end{equation}
Only the pole term has the direction of the first circle.
In the notation of \eqref{eq:orbit} we have
\begin{equation}\label{eq:entries}
	a_i=F_i+p(d_i+\eta\phi_i),\qquad
	b_i=F_i+p^{-1}(d_i+\eta\phi_i),\qquad c_i=F_i+d_i .
\end{equation}
Write $D_p=ww\tr$. Since $F_1$ and its derivative vanish at $T_0$,
we have $S_1=S_3$ and $S_1'=S_3'$ there.

\subsection{The second disk bundle}\label{sec:second}
Keep $S_1=S_3$ from $T_0$ to the second singular orbit and write
\begin{equation*}
	S_1=S_3=\begin{pmatrix}pd&c\\c&d/p\end{pmatrix},\qquad
	S_2=\begin{pmatrix}p\ell&L\\ L&\ell/p\end{pmatrix}.
\end{equation*}
Let $s=T_m-t$ be the distance to this orbit. By \eqref{eq:speeds}
and \eqref{eq:disk} the pole on the second axis is $C_*D_p/s^2$,
where
\begin{equation*}
	N=m(m+2),\qquad K=4\tau\eta=3/N,\qquad C_*=\frac1{4\eta}=\frac N{16}.
\end{equation*}
Indeed $C_*D_p=(p,1)\tr(p,1)/(4(p-1)^2)$.
The values to be matched at $T_0$ are read off from the third and
second blocks of \eqref{eq:law}. They are
\begin{equation}\label{eq:boundary}
	c_0=\frac{15}{196},\qquad L_0=\frac{63}{4},\qquad
	d_0-c_0=\frac{33K}{64},\qquad \ell_0-L_0=-\frac{15K}{64}.
\end{equation}

\sub{The radius of the disk}
If we used the pole alone for $L$, the boundary value would force
the radius to be $\sqrt{C_*/L_0}$. Then $L'_+=2L_0\sqrt{L_0/C_*}$
would tend to zero as $m$ increases, whereas $L'_-=128$.
Instead we fix the radius and let $C=s^2L$ vary. We take
\begin{equation*}
	\sigma=\frac4{17},\qquad T_m=T_0+\sigma,\qquad
	C_0=L_0\sigma^2=\frac{252}{289}.
\end{equation*}
This puts $C_0$ below $15/16$, the smallest value of $C_*$.
We shall see that $\sigma$ is still large enough for the derivative
of the transverse block at the common boundary.

\sub{The two transverse directions}
On the line $(a,s)$ in the Euclidean plane the rotation field
$(-s,a)$ has length $\rho=\sqrt{a^2+s^2}$. Observe that
\begin{equation*}
	(\rho+s)(\rho-s)=a^2,\qquad \partial_s(\rho+s)=\frac{\rho+s}{\rho},
	\qquad \partial_s(\rho-s)=-\frac{\rho-s}{\rho}.
\end{equation*}
Their half-sum and half-difference have precisely the parities
we need for the diagonal and cross entries. We multiply both
functions by the same even factor $f$ and add the same even
correction. After congruence by $D^{-1}$ the transverse block
then has eigenvalues $d\pm c$, with $c=sf$.

We choose $f$ so that $scL$ is constant. Then
$sL'/L-sc_s/c=1$, which simplifies the mixed terms in
\autoref{app:closing}. The change in $C$ grows with $m$, but
we want $sC_s$ to stay bounded. Since $sC_s=(s/\rho)^2\rho C_\rho$,
it suffices to prescribe
\begin{equation*}
	-16\rho C_\rho=2-C/C_* .
\end{equation*}
The right hand side lies between $1$ and $2$ as $C$ decreases
from $C_*$ to $C_0$. Solving with $C=C_*$ at $\rho=a$ and
$C=C_0$ at $s=\sigma$ gives
\begin{equation}\label{eq:scale}
	a=\frac{\sigma}{\sqrt{(2-C_0/C_*)^{2N}-1}},\qquad
	C=C_*\big(2-(\rho/a)^{1/N}\big).
\end{equation}
Here and below the subscript $0$ denotes the boundary value at
$s=\sigma$. Set $B=c_0L_0\sigma=135/476$ and $f=B/C$. We take
on the whole second disk
\begin{equation}\label{eq:right}
	\begin{aligned}
		c&=sf,\qquad L=C/s^2,\\
		d&=c_0+33K/64+(f-K)\rho-(f_0-K)\rho_0+K(s^2-\sigma^2)/4,\\
		\ell&=L-15K/64+K(s^2-\sigma^2)/4 .
	\end{aligned}
\end{equation}
Thus $d\pm c$ differ from $f(\rho\pm s)$ by the same function.
The constants give \eqref{eq:boundary}. The quadratic terms
supply convexity on the two axes, as we verify in \autoref{app:closing}.

\sub{The common boundary}
Write $E_p=D^2=\diag(p,1/p)$. Put
\begin{equation*}
	v=s/\rho,\quad \Gamma=C/C_*,\quad e=1/(16C),\quad q=(2-\Gamma)e .
\end{equation*}
Then $sf_s/f=-sC_s/C=qv^2$. Differentiating \eqref{eq:right} gives
\begin{equation*}
	(d-c)_s=-K+Ks/2-(1-v)\big(f(1-qv)-K\big).
\end{equation*}
Here $K/f=(119/180)\Gamma$ and $q\le1/(8C_0)<0.144$, so the last
parenthesis is positive. Throughout the paper terminating decimals
stand for exact rational numbers.

Reading $d,c$ from $S_3$ and $\ell,L$ from $S_2$ in
\eqref{eq:entries}, we obtain the left derivatives at $T_0$
\begin{equation*}
	c'_-=-128/343,\quad L'_-=128,\quad
	(d-c)'_-=7K/8,\quad(\ell-L)'_-=-K/8 .
\end{equation*}
On the right $\partial_t=-\partial_s$, whence
$[(d-c)']\ge[(\ell-L)']=K(1/4-\sigma)/2=K/136$.
Moreover $c'_+=-f_0(1+q_0v_0^2)$ and
$L'_+=(2+q_0v_0^2)L_0/\sigma$. Thus
\begin{equation}\label{eq:jump}
	\begin{aligned}
		{}[S'_1]=[S'_3]&\ge
		\left(\frac{128}{343}-\frac{c_0}{\sigma}
		\left(1+\frac1{8C_0}\right)\right)D_p+\frac K{136}E_p,\\
		{}[S'_2]&\ge(2L_0/\sigma-128)D_p+\frac K{136}E_p .
	\end{aligned}
\end{equation}
The two coefficients of $D_p$ are $683/526848$ and $47/8$,
respectively. Hence $[S']$ is positive definite.

\section{Curvature on the regular part}\label{sec:regular}

As in \autoref{sec:criterion}, we consider the Lie algebra vectors
$(x,0)$ and $(0,y)$ and write $x,y\in\R^3$.

\begin{proposition}\label{prop:regular}
	On each of the two regular intervals we have $S''>0$ and $\K>0$
	for $x\ne0$, $y\ne0$ and arbitrary radial components.
	At $T_0$ the inequalities hold with either choice of one-sided
	derivatives.
\end{proposition}

\subsection{The first disk bundle}\label{sec:angle}
On $0<t\le T_0$ we also estimate $\K$ in terms of the angle
$\theta$ between $x$ and $y$ in the bases of \autoref{sec:orbits}.
In the direct sum $(x,0)$ and $(0,y)$ are orthogonal for every
$\theta$. We shall see that for $0<u\le1/4$ and nonzero $x,y$,
\begin{equation}\label{eq:angle}
	\frac{\K}{|x|^2|y|^2}
	\ \ge\ \frac{1}{32}\sin^2\theta+\frac45u^2\cos^2\theta .
\end{equation}
When $x,y$ are parallel the lower bound has the same order in
$u$ as the quadratic correction in \eqref{eq:law}.

Write $m_i=x_iy_i$ and $K_i=-\det S_i'$. For cyclic $(i,j,k)$
put
\begin{equation*}
	V_k=x_i y_j-x_j y_i,\qquad U_k=u(x_i y_j+x_j y_i).
\end{equation*}
Here and in \autoref{app:reduction} the indices in a cyclic triple
denote the three axes. We have $V=x\times y$. For $u>0$ the sums
$U_k/u$ and differences $V_k$ determine all off-diagonal entries
of $xy\tr$. Its diagonal entries are the $m_i$.

For convenience set $r_1=1+T_0=7/4$. We first show that
\begin{equation}\label{eq:axis-bound}
	K_i\ge\frac{24u^2}{5r_i^2}\qquad (i=1,2,3).
\end{equation}
For $i=2,3$ we have by \eqref{eq:transverse}
\begin{equation*}
	\frac{K_i r_i^2}{6u^2}
	=(1+\eta/4)(1-\tau\eta r_i^4/2)
	\ge(1+\eta/4)(1-9\eta/10)>4/5 ,
\end{equation*}
since $\tau(7/4)^4/2<9/10$ and $0<\eta\le4/15$.

On the first axis write $a=7/8$, $b=512/1029$, so that
$\phi_1'=at$ and $d_1'=-bt$. By \eqref{eq:entries},
\begin{equation*}
	K_1=\eta\big(((2+\eta)a-b)t(-F_1')+a(2b-\eta a)t^2\big).
\end{equation*}
Now $t(-F_1')=(T_0^2-t^2)(T_0^2+t^2)/(8t^2T_0^4)$ and
$(2a-b)/(4T_0^4)>2ab$. It follows that
$K_1(t)\ge K_1(T_0)=K_3(T_0)$, proving \eqref{eq:axis-bound}.

\begin{lemma}\label{lem:mixed}
	For the blocks in \eqref{eq:law} and arbitrary radial components,
	\begin{equation}\label{eq:strong}
		\K\ge\sum_i K_i m_i^2+
		\frac{|V|^2+|U|^2}{32(1-u^2)^2}.
	\end{equation}
	Moreover, $S^{\prime\prime}>0$ for $0<t\le T_0$.
\end{lemma}

The diagonal terms are exactly the torus contributions in
\eqref{eq:torus} with zero radial components. For the remaining terms
we group $x_i y_j,x_j y_i$ with $\alpha x_k,\beta y_k$.
In \autoref{app:reduction} we prove positivity even when these four
variables are independent.

\begin{proof}[Proof of \eqref{eq:angle}]
	We have $|U|^2=u^2(|V|^2+2\ip{x}{y}^2-2\sum_i m_i^2)$.
	As $r_i^2/16<1/5$, \eqref{eq:strong} and \eqref{eq:axis-bound} give
	\begin{equation*}
		\K\ge\frac{|V|^2}{32}+u^2\left(\frac{\ip{x}{y}^2}{16}
		+\frac{23}{5}\sum_i\frac{m_i^2}{r_i^2}\right).
	\end{equation*}
	By Cauchy--Schwarz the sum is at least
	$\ip{x}{y}^2/\sum_i r_i^2$. Since $\sum_i r_i^2\le99/16$ and
	$1/16+23\cdot16/(5\cdot99)>4/5$, this proves \eqref{eq:angle}.
\end{proof}

\subsection{The second disk bundle}\label{sec:closing}
Since $S_1=S_3$, simultaneous rotations about $e_2$ preserve
the metric on the regular cover. Write
\begin{equation*}
	x=x_0+Xe_2,\qquad y=y_0+Ye_2,\qquad x_0,y_0\perp e_2.
\end{equation*}
The projections $x_0,y_0$ span a parallelogram of oriented area
$[x_0,y_0]_0=e_2\cdot(x_0\times y_0)$. To see how this area enters
\eqref{eq:reg}, write the radial components as $\beta_0,-\alpha_0$
and put
\begin{equation*}
	\mathcal U=p\alpha_0 x_0+\beta_0 y_0,\qquad Z=p\alpha_0X+\beta_0Y.
\end{equation*}
The parallelogram spanned by $\mathcal U$ and $Xy_0-Yx_0$ has
oriented area $Z$ times that of the first one, since the coefficient
matrix $\left(\begin{smallmatrix}p\alpha_0&-Y\\
\beta_0&X\end{smallmatrix}\right)$ has determinant $Z$. In other words,
\begin{equation}\label{eq:twoareas}
	[\mathcal U,Xy_0-Yx_0]_0=Z[x_0,y_0]_0 .
\end{equation}
In \autoref{app:closing} we use these two expressions for the same
area to estimate one mixed term by two different pairs of squares.
Their contributions add up to the left hand side of
\eqref{eq:splitclose}.

\begin{lemma}\label{lem:closing}
	On the second disk, $T_0\le t<T_m$, we have $S''>0$ and
	$\K>0$ whenever $x\ne0$, $y\ne0$, with arbitrary radial components.
\end{lemma}

\begin{proof}[Proof of \autoref{prop:regular}]
	Apply \autoref{lem:mixed} and \eqref{eq:angle} on the first disk and
	\autoref{lem:closing} on the second.
\end{proof}

\section{The singular orbits and the proof of the main theorem}\label{sec:finish}

\subsection{Smoothness at the singular orbits}\label{sec:diskcheck}
We check \eqref{eq:disk} for these explicit formulas. At the first end
$F_1-1/(16t^2)$ is even and smooth. The other two blocks are exchanged
by reflection. For each of their three entries the half-sum is smooth
in $t^2$ and the half-difference is $t$ times a smooth function of
$t^2$. On the transverse two-plane the scalar part is invariant.
Conjugating its traceless diagonal part by a rotation of angle $2s$
gives a linear combination of
$\left(\begin{smallmatrix}1&0\\0&-1\end{smallmatrix}\right)$ and
$\left(\begin{smallmatrix}0&1\\1&0\end{smallmatrix}\right)$ with
coefficients $\cos(4s),\sin(4s)$. Since $U_-$ acts on the normal
disk with angular speed four, multiplying these coefficients by $t$
gives the two Cartesian coordinates on the disk. This applies to
both ideals and to the off-diagonal block.

At the other end, by \eqref{eq:scale}, $C-C_*$ is a smooth function of $s^2$ vanishing
at zero. Thus $L-C_*/s^2$, $\ell-L$ and $d$ are smooth and even,
and $C_*D_p=U_+\otimes U_+/\omega_+^2$ on the axial block.
The two transverse spaces rotate at speeds $2p$ and $2$ with
difference $\omega_+$. Their cross block $c\Id$ therefore extends as
$f(|z|)(z_1\Id+z_2J_\perp)$, with its transpose in the opposite
position and $J_\perp$ a quarter turn. The simultaneous half-turn
about $e_1$ acts by reflection on both transverse planes, changing
the sign of $J_\perp$ and that of $z_2$ on the disk. In both
constructions $H$ fixes the reference ray, preserves the blocks
and normalizes the circle. This proves equivariance under
$K_\pm=K_\pm^0 H$. We may now choose a single $\Lambda$ as in
\autoref{sec:orbits}.

\subsection{Curvature at the singular orbits}\label{sec:singular}
The correction in $\K$ absorbs the vertical bracket in the disk
quotient. We can therefore work directly at the center of each disk.

\begin{lemma}\label{lem:singular}
	At both singular orbits, $\K>0$ for every independent pair with
	$[x,y]=0$ and $Q\perp\ker P$.
\end{lemma}
\begin{proof}
	At $[1,0]$ write $U=U_\pm$, so $\ker P=\R U$. Use tildes for
	the left $G$-action on the total space in \eqref{eq:disk}, and put
	$A(z)=\Lambda\Id+B(z)$. At $(1,0)$ write $A=A(0)$. The horizontal
	lifts are $\widetilde V=(Ax,n)$ and $\widetilde W=(Ay,q)$ with
	$x,y\perp U$, as seen by pairing with $(Z,0)$. In particular
	$PAx=x$ on $U^\perp$.

	Let $\zeta$ be the Killing field of the right isotropy action,
	so $\zeta=(U,0)$ at $(1,0)$. Put $h=|\zeta|^2$ and
	$b=2\widetilde g(\widetilde\nabla_{\widetilde V}\zeta,\widetilde W)$.
	The horizontal lift of $Z^*$ is
	$\widetilde Z^*-\widetilde g(\widetilde Z^*,\zeta)\zeta/h$,
	where $h$ in this expression is evaluated at the variable point.
	Differentiate along $\widetilde V$ and pair with $\widetilde W$.
	The derivative of the coefficient of $\zeta$ drops out, and
	$\widetilde g(\widetilde Z^*,\zeta)=\ip{Z}{A^{-1}U}$ at the center.
	The vertical part of the bracket of horizontal lifts is $-b\zeta/h$.
	It follows that
	\begin{equation*}
		\widetilde Q=Q+\frac bh A^{-1}U,\qquad
		4K_g=4K_{\widetilde g}+3b^2/h,
	\end{equation*}
	where the second identity is O'Neill's formula. Since $Q\perp U$,
	$PAQ=Q$ and $h=\ip{A^{-1}U}{U}$, we obtain
	\begin{equation*}
		\ip{A\widetilde Q}{\widetilde Q}
		=\ip{P^\dagger Q}{Q}+b^2/h,\qquad \K_g=\K_{\widetilde g}.
	\end{equation*}
	We apply \eqref{eq:multibase} to the lifts.

	\sub{Dependent $x,y$}
	The plane contains a unit normal $n$, which we take as $V$.
	The slice action gives $0=\ip{Q}{U}=\pm2\omega\det(n,q)$, so we can
	remove $q$ by a change of basis. Then $y\ne0$ and
	$\K=2\ip{A_{nn}y}{y}>0$. Indeed the pole annihilates $y$.
	At the second end the axial form on $U^\perp$ is $(K/2)E_p$
	and the transverse blocks are $d''(0)E_p$, where
	$d''(0)=(f(0)-K)/a+af''(0)+K/2>0$ since
	$f(0)=16B/N>K$ and $f''(0)=f(0)/(Na^2)>0$. At the first end the
	transverse blocks of $A_{nn}$ are $6D_p+2\tau\eta E_p$ on a
	reference ray. On axial vectors $(v,-v)$ the quadratic form is
	$\eta v^2((2+\eta)7/8-512/1029)$.

	\sub{Independent $x,y$}
	As on the regular part we may choose $x,y$ in distinct ideals.
	Since they are perpendicular to $U$, both are transverse to
	the collapsing axis in their respective ideals. The operators $A,A_i$
	preserve the sum
	of the two transverse planes. Brackets of transverse vectors are
	axial, so $E_i-A_iD$ is axial and the linear terms vanish.
	At the second end the orbit term vanishes too, since the
	transverse cross block is zero. Its derivatives $f(0)\Id,f(0)J_\perp$
	yield the dot product and determinant, respectively. Thus
	\begin{equation*}
		\K=f(0)^2|x|^2|y|^2+
		2d''(0)\big(p|x|^2|q|^2+p^{-1}|y|^2|n|^2\big)>0 .
	\end{equation*}

	At the first end put $H=\ip{x}{y}$, $J=\det(x,y)$ and $l=1-\tau\eta$.
	The isotropy acts at speed two on both transverse planes and
	at speed four on the normal plane. In compatible orientations,
	using $X=Ax$ and the cross entry $3/4$, we have
	\begin{equation*}
		0=\ip{Q}{U}=2\ip{[U,X]}{y}+8\det(n,q)=3J+8\det(n,q).
	\end{equation*}
	Indeed the second component of $X$ is $3x/4$.
	In the orbit term $[x,Y]$ and $[X,y]$ have axial entries $3J/2$
	in their respective ideals. The finite part of $F_1$ at zero is $-2/9$. Substitution of
	the remaining axial block from \eqref{eq:law}, with $d_*=d_1(0)=297/1372>3/14$, gives
	\begin{equation*}
		O=9J^2\left[-\frac23+d_*+
		(2+\eta)\left(d_*+\frac{9\eta}{64}-\frac34\right)\right]
		\ge-15J^2 .
	\end{equation*}
	Here we used $d_*>3/14$ and $2+\eta\le34/15$.
	On the transverse spaces the first derivatives are
	$2\left(\begin{smallmatrix}pl&1\\1&l/p\end{smallmatrix}\right)\otimes T_i$,
	where $T_1=\diag(1,-1)$ and $T_2$ interchanges the two coordinates.
	Using $\sum_i\ip{T_i x}{y}^2=H^2+J^2$ and
	$\sum_i\ip{T_i x}{x}\ip{T_i y}{y}=H^2-J^2$, the first derivative
	terms in \eqref{eq:multibase} sum to
	$4(1-l^2)H^2+4(1+l^2)J^2$.
	The transverse Hessian is $\delta_{ij}(6D_p+2\tau\eta E_p)$
	on each axis. Its contribution is at least
	\begin{equation*}
		12\|\sqrt p\,xq\tr-p^{-1/2}yn\tr\|_F^2
		\ge24|J\det(n,q)|=9J^2,
	\end{equation*}
	since the squared Frobenius norm dominates twice the absolute
	determinant. Hence $\K\ge4(1-l^2)H^2+(4l^2-2)J^2>0$,
	as $19/20\le l<1$ and $H^2+J^2=|x|^2|y|^2$.
\end{proof}

\subsection{Smoothing and completion of the proof}\label{sec:smoothing}
Cut $H_m$ along the principal orbit at $T_0$.
On each of the two compact pieces \eqref{eq:cheeger} holds up to
the boundary by \autoref{prop:regular} and \autoref{lem:singular}.
By \autoref{lem:cheeger} we may therefore increase $\Lambda$ by
the same amount on both pieces so that their sectional
curvatures have a common lower bound $\kappa>0$. We fix this
$\Lambda$ for the rest of the proof.

\begin{remark}\label{rem:uniform}
	The regular estimates are uniform up to both ends for each fixed $m$.
	Indeed, let $\lambda>0$ be the common deformation parameter just
	chosen and let $g$ denote the metric before deformation. On a
	regular orbit with $[x,y]=0$, monotonicity in \eqref{eq:cheegerformula}
	gives
	\begin{equation*}
		\K_g(V,W)\ge 4K_{g_\lambda}(L_\lambda V,L_\lambda W)
		\ge 4\kappa |L_\lambda V\wedge L_\lambda W|^2_{g_\lambda}.
	\end{equation*}
	The lifts give $L_\lambda^*g_\lambda
	=g+\lambda\langle\xi^*\cdot,\xi^*\cdot\rangle$. Keeping just
	$dt^2$ from $g$ and applying the area bound first to a radial
	plane and then to a pair as in \autoref{sec:regular} gives
	\begin{equation*}
		2S''\ge b_m\Id,\quad
		\K_g\ge b_m\big(|x|^2|y|^2+\alpha^2|x|^2+\beta^2|y|^2\big),
	\end{equation*}
	where $b_m=4\kappa\min(\lambda,\lambda^2)$. Both estimates hold
	with one-sided derivatives at $T_0$.
\end{remark}

We can now see the geometric meaning of \eqref{eq:jump}.
At the cut the two sides induce the same metric $P$ on the
principal orbit. Take $\mathrm{II}(X,Y)=g(\nabla_XY,\nu)$
with the inward unit normal $\nu$. The normals on the left
and right are $-T$ and $T$, respectively. Since $P'=-PS'P$,
\begin{equation}\label{eq:gluing}
	\mathrm{II}_-+\mathrm{II}_+
	=\tfrac12(P'_- - P'_+)=\tfrac12 P[S']P>0 .
\end{equation}
By Kosovskii's gluing theorem \cite[Theorem~1.1]{Kosovskii},
$H_m$ with this length metric has Alexandrov curvature at least
$\kappa$. We use \eqref{eq:gluing} to smooth the metric equivariantly.

\begin{lemma}\label{lem:smooth}
	For every $0<\varepsilon<\kappa$ there is a smooth $G$-invariant
	metric with $\sec>\kappa-\varepsilon$ agreeing with the given
	metric outside an arbitrarily small neighborhood of the join.
\end{lemma}
\begin{proof}
	Put $S_*=S(T_0)$ and $J=[S']>0$.
	Keeping $S_*$ fixed, we consider the segment
	\begin{equation*}
		(S_*,S'_-+\theta J,(1-\theta)S''_-+\theta S''_+),
		\qquad 0\le\theta\le1 .
	\end{equation*}
	Fix independent $V,W$ as in \eqref{eq:reg}. Since $A$ is fixed,
	so are $x,y,\ell$ and $|V\wedge W|_g$.
	By the proof of \autoref{lem:formula},
	\begin{equation*}
		Q=D-P(E+S'\ell),\qquad Q_\theta=Q_- -\theta PJ\ell .
	\end{equation*}
	In view of \eqref{eq:reg} the coefficient of $\theta^2$ in
	$4K_g=\K-3\ip{AQ}{Q}$ is
	\begin{equation*}
		\ip{Jx}{y}^2-\ip{Jx}{x}\ip{Jy}{y}
		-3\ip{PJ\ell}{J\ell}\le0 .
	\end{equation*}
	Here the first two terms have nonpositive sum by Cauchy--Schwarz.
	Thus the sectional curvature of every plane is concave along
	the segment and is at least $\kappa$ there. By compactness of
	the Grassmannian, $\sec>\kappa-\varepsilon$ on a neighborhood
	of this segment.

	Now convolve $S$ near $T_0$ with a nonnegative mollifier
	$\varphi_\delta$ of integral one supported in $(-\delta,\delta)$.
	We have
	\begin{equation*}
		S_\delta'=S'_{\rm pw}*\varphi_\delta,\qquad
		S_\delta''=S''_{\rm pw}*\varphi_\delta+J\varphi_\delta(t-T_0) ,
	\end{equation*}
	where the subscript denotes differentiation on the two pieces.
	The averages of $S,S'_{\rm pw},S''_{\rm pw}$ use the same weights
	on the two sides. By one-sided continuity they lie in the above
	neighborhood for $|t-T_0|$ and $\delta$ sufficiently small.
	At the averaged metric the last summand in $S_\delta''$ adds
	\begin{equation*}
		2\varphi_\delta(t-T_0)\ip{J\ell}{\ell}\ge0
	\end{equation*}
	to $4K_g$ by \eqref{eq:reg}, since $Q$ is independent of $S''$.
	The area is unchanged.
	Away from the join we have $C^2$ convergence on compact intervals.
	A fixed smooth cutoff there restores the original metric, preserving
	the curvature bound and the block form in \eqref{eq:orbit}.
\end{proof}

\begin{proof}[Proof of \autoref{thm:main}]
	For $k\ge2$ apply \autoref{lem:smooth} with $\varepsilon=\kappa/2$
	to $H_{2k-1}$ and $H_{2k}$. Lifting to $P_k$ and $Q_k$ gives
	the desired $S^3\times S^3$-invariant metrics by \autoref{sec:orbits}.
	For $k=1$ use the round metric on $P_1$ and the homogeneous
	positively curved metric on $Q_1$ as in \cite{GWZ}.
\end{proof}

\clearpage
\appendix
\section{The mixed terms on the second disk bundle}\label{app:closing}
We prove \autoref{lem:closing}. The area identity \eqref{eq:twoareas}
lets us absorb one product by two pairs of squares. We first find
the sum of their contributions and then estimate it by concavity.

\subsection{Completing the square}
Use the notation of \autoref{sec:closing}, put $J=[x_0,y_0]_0$,
$H=x_0\cdot y_0$, $A_\pm=Xy_0\pm Yx_0$, and set
\begin{equation*}
	w=L-\ell+d,\quad \nu_1=L-p(L-w),\quad \nu_2=L-(L-w)/p .
\end{equation*}
In the orbit term $O$ of \eqref{eq:reg} alone, the diagonal operators can be
reduced to their axial parts $p(\ell-d)e_2e_2\tr$ and
$(\ell-d)e_2e_2\tr/p$. The cross operator is $c\Id+(L-c)e_2e_2\tr$.
We keep the full derivatives in all other terms. Expanding the
brackets as twice the cross product gives
\begin{align*}
	O/16={}&(3L-\nu_1-\nu_2)c^2J^2-c(c^2+\nu_1\nu_2)HXY\\
	&+\nu_1 c^2|Xy_0|^2+\nu_2 c^2|Yx_0|^2,\\
	\ip{E'-A'D}{\alpha_0 x+\beta_0 y}
	&=-2J(F_1\alpha_0 X+F_2\beta_0Y),\\
	F_i&=c\big(L'+2(L'-\nu_i')\big)-c'\nu_i .
\end{align*}
Here $\nu_1'=L'-p(L'-w')$ and similarly for $\nu_2'$.
The first derivative products give
\begin{equation*}
	(c'H+L'XY)^2-(d'|x_0|^2+\ell'X^2)(d'|y_0|^2+\ell'Y^2).
\end{equation*}

To separate the size of the pole put
\begin{equation*}
	\begin{gathered}
		r=c/L,\quad b=w/L,\quad h=sL'/L,\quad h_1=s\ell'/L,\quad
		\mathcal H=s^2L''/L,\\
		\beta=c_s/f,\quad\lambda=d_s/f,\quad\mu=w_s/f,\quad W=s^2c''/c,\\
		\Xi=2\mu r+\beta b,\quad M=h-2\beta+\Xi,\quad T=3h+\Xi,\\
		\Sigma=6+2\eta-(4+2\eta)b-2e\lambda^2.
	\end{gathered}
\end{equation*}
Here and below $\partial_t=-\partial_s$, $e=1/(16C)$,
$\Gamma=C/C_*$ and $\Gamma e=1/N=\eta/4$. Define
\begin{align*}
	\widehat\kappa&=(1-b)(1-r)-(b-r)^2/\eta+
	(\lambda h_1-\beta h)/(2\Gamma),\qquad \kappa=\Gamma\widehat\kappa,\\
	d_A&=(\lambda h_1+\beta h)/2-\Gamma(1-b)(1+r)+(b+r)^2/(4e),\\
	E&=-\sqrt{\Gamma(1+\Gamma e)/e}\,r(1-b).
\end{align*}
The scalar $E$ here replaces the bracket notation. With
\begin{equation*}
	j=\sqrt{8c}\,sJ,\quad z_0=\sqrt{2/(pc)}\,Z,\qquad
	\mathcal V=(4s/\sqrt p)\,e_2\times\mathcal U
\end{equation*}
we have $jz_0=\mathcal V\cdot A_-$. Substituting the preceding
expansions into \eqref{eq:reg} yields
\begin{equation}\label{eq:major}
	\begin{aligned}
		\K={}&(c'^2-d'^2)H^2+(L'^2-\ell'^2)X^2Y^2+\frac{cL}{s^2}\mathcal Q\\
		&+\frac2p\big((d''-c'')R_\perp+(\ell''-L'')R_\parallel\big),\\
		R_\perp={}&p^2\alpha_0^2|x_0|^2+\beta_0^2|y_0|^2,\qquad
		R_\parallel=p^2\alpha_0^2X^2+\beta_0^2Y^2,\\
		\mathcal Q={}&\Sigma j^2+\mathcal H z_0^2-2\sqrt{1+\Gamma e}\,Tjz_0+2eW|\mathcal V|^2\\
		&+d_A|A_-|^2+2E A_-\cdot A_++\kappa|A_+|^2
		-2\sqrt{\Gamma e}\,M\mathcal V\cdot A_+ .
	\end{aligned}
\end{equation}
For the $A_\pm$ terms use
$(\nu_1\pm c)(\nu_2\pm c)/L^2=(b\pm r)^2-\eta(1-b)(1\pm r)$.
For the mixed terms use $[\mathcal U,A_+]_0=J(p\alpha_0X-\beta_0Y)$ and
\begin{equation*}
	\frac{s\sqrt p}{2cL}(F_1/p\pm F_2)
	=\begin{cases}\sqrt{1+\Gamma e}\,T & (+),\\
	\sqrt{\Gamma e}\,M & (-).
	\end{cases}
\end{equation*}
For $\kappa>0$ subtract the square
\begin{equation*}
	\kappa^{-1}|\kappa A_++E A_--\sqrt{\Gamma e}\,M\mathcal V|^2
\end{equation*}
from $\mathcal Q$. Write
\begin{align*}
	D&=d_A-E^2/\kappa,\qquad W_*=W-M^2/(2\widehat\kappa),\\
	T_*&=\sqrt{1+\Gamma e}\left(T+\frac{r(1-b)M}{\widehat\kappa}\right).
\end{align*}
The remainder is
\begin{equation*}
	\Sigma j^2+\mathcal H z_0^2+D|A_-|^2+2eW_*|\mathcal V|^2-2T_*jz_0 .
\end{equation*}
With positive diagonal coefficients, it is positive definite on
the variables subject to the area identity if
\begin{equation}\label{eq:splitclose}
	\sqrt{\Sigma\mathcal H}+\sqrt{2eDW_*}>|T_*|.
\end{equation}
Indeed the two pairs of squares bound respectively $2|jz_0|$
times the two radicals, since $|jz_0|\le|\mathcal V||A_-|$.
This leaves a positive fraction of both pairs. Together with
\eqref{eq:derivatives} below this proves strict positivity in
\eqref{eq:major}, since
$H^2+J^2+X^2Y^2+(|A_+|^2+|A_-|^2)/2=|x|^2|y|^2$.

\subsection{Estimates on the whole disk}
Use $v=s/\rho$ as in \autoref{sec:second}. Write
$z=K/f=\alpha_*\Gamma$ with $\alpha_*=119/180$, and put
\begin{equation*}
	U=v^2,\qquad F=2-\Gamma,\qquad q=Fe,\qquad\chi=qU .
\end{equation*}
We have
$0<e\le289/4032<0.072$, $1\le F<2$ and $0<q<0.144$.
Using $sv_s=v(1-U)$ and $sq_s=2eqU$ gives
\begin{gather*}
	\beta=1+\chi,\quad h=2+\chi,\quad M=\Xi-\chi,\\
	\mu=v(1+q-z),\quad\lambda=\mu+sz/2,\quad h_1=h-rsz/2,\\
	\mathcal H=6+\chi(3+2U-\Gamma eU),\quad W=\chi[3-2U+(2+F)eU] .
\end{gather*}
We have $\beta-\lambda=(1-v)(1-qv)+zv(1-\rho/2)$ and
\begin{equation*}
	\frac{\rho(d''-c''-K/2)}{f(1-U)}
	=1+q-z-q\frac{v[3+2v-(2+F)ev]}{1+v}.
\end{equation*}
Since $v(3+2v)/(1+v)\le5/2$, the right side is at least
$1-z-3q/2>0$. Using $r<1$ and $\rho<0.253$ as verified below gives
\begin{equation}\label{eq:derivatives}
	0<\lambda<\beta,\; 0<h_1<h,\;
	d''-c''>K/2=\ell''-L'',\; c'',L''>0 .
\end{equation}
In particular
$S''\ge (K/2)\bigoplus_{i=1}^3 E_p$.

\sub{The ratios $r$ and $b$}
For $P_2$ we have $N=15$. For all other $m\ge3$ we have
$N\ge24$, with equality for $Q_2$. We claim that $Na<1.38$ and
\begin{equation*}
	\rho_0<0.253\quad(N=15),\qquad \rho_0<0.2353\quad(N\ge24).
\end{equation*}
For $N=15$ use $2-C_0/C_*=1546/1445$ in \eqref{eq:scale} and
square. For $N\ge24$ we have
$2-C_0/C_*\ge410/289>7/5$. Hence
\begin{equation*}
	N^2a^2\le\frac{N^2\sigma^2}{(7/5)^{2N}-1}
	\le\frac{24^2\sigma^2}{(7/5)^{48}-1}.
\end{equation*}
In the second inequality the denominator grows by a factor greater
than $(7/5)^2$ when $N$ increases by one, whereas the numerator
grows by a factor at most $(25/24)^2$. This gives both bounds
using $\rho_0^2=\sigma^2+a^2$.
Since $w_s=f\mu>0$ and $w(\sigma)=c_0+3K/4$,
\begin{equation*}
	\frac{r}{ev^3}\le16f_0\rho_0^3,\qquad
	\frac{b}{eU}\le16\rho_0^2(c_0+3K/4).
\end{equation*}
Also $0<w-c<3.46/N$ by
\begin{equation*}
	w-c=K(3/4+\rho_0-\rho)+f(\rho-s)-f_0(\rho_0-\sigma)
\end{equation*}
and $0\le\rho-s\le a$. Indeed $N(w-c)$ lies between
$9/4-1.38f_0$ and $3(3/4+0.253)+1.38f_0$.
Consequently $0<b-r<3.55eU/N$.
The preceding bounds give
\begin{equation*}
	\begin{array}{c|ccc}
		&r/(ev^3)& b/(eU)&q\\ \hline
		N=15&<0.085&<0.233&<0.077\\
		N\ge24&<0.068&<0.068+0.144\Gamma&<0.144 .
	\end{array}
\end{equation*}
For the second row use $1/N=\Gamma e$ and $e<0.072$.
In the first row $\Gamma\ge16C_0/15>0.93$. Substituting the rows separately
in $\Xi=2\mu r+\beta b$ and using $\eta=4/N$ gives
\begin{equation}\label{eq:small}
	\frac{\Xi}{eU}\le0.24+0.10\Gamma,\qquad
	\frac{(4+2\eta)b}{eU}\le0.28+0.60\Gamma+3.6\Gamma e .
\end{equation}
For example, in the second row the first ratio is at most
$0.136(1.144-z)+1.144(0.068+0.144\Gamma)$.

\sub{A lower bound for $\widehat\kappa$}
Since $F=(1-U)^{-1/(2N)}$, concavity of $x^{1/(2N)}$ gives
$1-\Gamma=F-1\le U/(2N(1-U))$. Using $\Gamma e=1/N$ we get
\begin{equation*}
	\frac{(1-v)(1-\Gamma)}{\Gamma}
	\le\frac{eU}{2(1+v)}\le ev/4 .
\end{equation*}
Use $\lambda h_1=\mu h+(sz/2)(h-\lambda r)\ge\mu h$,
$\beta-\mu=(1-v)(1-qv)+zv$ and
$(1+\chi/2)(1-qv)\le1$. Then
\begin{equation*}
	\widehat\kappa\ge
	v[1-e/4-\alpha_*(1+q/2)]-b-r-(b-r)^2/\eta>v/4.
\end{equation*}
For $N\ge24$ the bound preceding the table gives
\begin{equation*}
	\frac{b+r}{eU}<0.068+16\cdot0.2353^2(c_0+9/(4N))<0.136+2/N .
\end{equation*}
For $N=15$ the table gives $0.318$ as an upper bound.
Thus $b+r\le(0.153+2.5/N)eU$ in either case. Also
$(b-r)^2/\eta<0.0012U$ and $q=2e-1/N$. After division by $v$
the lower bound for $\widehat\kappa$ is at least
\begin{equation*}
	1-\alpha_*-0.0012-(0.403+\alpha_*)e+(\alpha_*/2-2.5e)/N>0.26 .
\end{equation*}
Thus $E^2/\kappa<0.031ev^5$, while $-\chi<M<0$ by
\eqref{eq:small}. From $(1-b)(1+r)\le1$ we get
\begin{align*}
	D&\ge (1+\chi/2)(1+\chi+\mu)-\Gamma-0.031ev^5\\
	&\ge U D_0,\qquad D_0=2-1.67\Gamma+(4.8-2.5\Gamma)e,\\
	W_*&\ge \chi V_0,\qquad V_0=3-2U-2e(1-U).
\end{align*}
For the second inequality for $D$, use $\mu\ge U(1+q-z)$ and
$1-\Gamma\ge U(1-\Gamma)$. Dropping the nonnegative term
$\chi(\chi+\mu)/2$ gives
\begin{equation*}
	D\ge U\big[2-(1+\alpha_*)\Gamma+(5F/2-0.031)e\big]\ge UD_0 .
\end{equation*}
For $W_*$ use $W-\chi V_0=\chi e(2+FU)$ and
$M^2/(2\widehat\kappa)\le2\chi^2/v\le\chi e(2+FU)$, since
$F(2v-v^2)\le2$.

\subsection{The two endpoint inequalities}
By \eqref{eq:small} and $\lambda/v\le1+q-0.57\Gamma$,
\begin{equation*}
	\Sigma\ge6+eS_0,\qquad \mathcal H\ge6+eH_0,\qquad 0<T_*\le6+eT_1,
\end{equation*}
where
\begin{align*}
	S_0&=8\Gamma-U[0.28+0.60\Gamma+3.6e\Gamma+2(1+Fe-0.57\Gamma)^2],\\
	H_0&=U[F(3+2U)-2\Gamma eU],\\
	T_1&=3\Gamma+(3F+0.24+0.10\Gamma+3.12e\Gamma)U .
\end{align*}
Indeed $-4r\chi/v\le r(1-b)M/\widehat\kappa\le0$ and
$\sqrt{1+\Gamma e}\le1+\Gamma e/2$.
In particular all four diagonal coefficients in the remainder
are positive. The left hand side of \eqref{eq:splitclose} minus the
right hand side, divided by $e$, is at least
\begin{equation*}
	\Phi(\Gamma)=
	\frac{\sqrt{(6+eS_0)(6+eH_0)}-6}{e}
	+U\sqrt{2FD_0V_0}-T_1 .
\end{equation*}
For fixed $U,e$ this lower bound is concave on $[0,1]$.
Indeed $S_0$ is concave, $H_0,F,D_0,T_1$ are affine, and the
geometric mean is increasing and concave on the positive quadrant.
Both radicands stay positive on this extended interval. Indeed
$S_0\ge-2.9$ by its endpoint values, $H_0\ge0$, $D_0\ge0.33$
and $V_0\ge1$.

At either endpoint the first term is at least
$(S_0+H_0)/2-e(S_0-H_0)^2/48$. Indeed, for $a,b>0$ with
$ab\ge36$, rationalizing gives
\begin{equation*}
	(a+b)/2-\sqrt{ab}=\frac{(a-b)^2}{4((a+b)/2+\sqrt{ab})}
	\le\frac{(a-b)^2}{48}.
\end{equation*}
At $\Gamma=0$ we have $S_0\ge-2.9U$ and
$H_0=(6+4U)U$, so the product condition holds. Hence
\begin{align*}
	\Phi(0)&\ge1.55U+(2-3.5e)U^2+2U\sqrt{D_0V_0}-6.24U\\
	&\ge0.11U .
\end{align*}
Here the chord in $U$ gives
$2\sqrt{D_0V_0}\ge4.8(1-U)+(2.8+3.5e)U$.
The endpoint bounds follow by squaring at $e=0,0.072$ and concavity.

At $\Gamma=1$, $S_0=8-b_0U$ with $1\le b_0\le1.644$ and
$H_0=3U+2(1-e)U^2$. Hence $0\le S_0-H_0\le8-4U$.
Also $\sqrt{2D_0V_0}\ge\sqrt{0.66+4.6e}\ge0.77+3.12e$
by the same endpoint test. Substitution gives
\begin{equation*}
	\Phi(1)\ge0.904(1-U)^2+0.012U>0.0119.
\end{equation*}
By concavity $\Phi(\Gamma)\ge(1-\Gamma)\Phi(0)+\Gamma\Phi(1)$.
The difference in \eqref{eq:splitclose} is therefore at least
$e\Phi(\Gamma)>1/(100N)$ since $\Gamma e=1/N$. This completes
the proof of \autoref{lem:closing}.

\section{The three quadratic forms on the first disk bundle}\label{app:reduction}

We prove \autoref{lem:mixed}. Use \eqref{eq:entries} in \eqref{eq:reg} and put $H=1-t^2$.

\subsection{Separating the axes}
For cyclic $(i,j,k)$ put $g_i=c_i'$, $M_{ij}=x_i y_j$,
$A_k=\alpha x_k$ and $B_k=\beta y_k$. Write
\begin{equation*}
	\begin{aligned}
		C_i(q)&=g_i(q_j-q_k)+2c_i(q'_j-q'_k)+g_jc_k-g_kc_j,\\
		n_{ij}&=16\{c_j^2(a_k-a_i)+c_i^2(b_k-b_j)+c_ic_jc_k\}-a_i'b_j',\\
		q_{ij}&=g_i g_j-8\{(2a_k+2b_k-a_i-b_i-a_j-b_j)c_ic_j\\
		&\hspace{42mm} + c_k[c_i^2+c_j^2+(a_i-a_j)(b_i-b_j)]\}.
	\end{aligned}
\end{equation*}
In $n_{ji}$ interchange $i,j$ with $k$ fixed. Put $w_k=(M_{ij},M_{ji},A_k,B_k)\tr$.
For any two triples $P^a,P^b$, evaluating \eqref{eq:reg} with the
Lie algebra vectors $(x,0)$ and $(0,y)$ gives
\begin{equation}\label{eq:raw}
	\K=\sum_k (g_k^2-a_k'b_k') M_{kk}^2+\sum_k w_k\tr R_k w_k ,
\end{equation}
{\small
\setlength{\arraycolsep}{3pt}
\begin{equation*}
	R_k=\begin{pmatrix}
		n_{ij}&q_{ij}&4P_j^a&4(C_i(b)+P_i^b)\\
		q_{ij}&n_{ji}&-4(C_i(a)+P_i^a)&-4P_j^b\\
		4P_j^a&-4(C_i(a)+P_i^a)&2a_k''&2c_k''\\
		4(C_i(b)+P_i^b)&-4P_j^b&2c_k''&2b_k''
	\end{pmatrix}.
\end{equation*}
}
To verify the identity, use componentwise products to write
$X=(ax,cx)$, $Y=(cy,by)$. The components of $[x,Y]$ and
$[X,y]$ on axis $k$ in their respective ideals are
$2(c_jM_{ij}-c_iM_{ji})$ and $2(c_iM_{ij}-c_jM_{ji})$.
The two components of $[X,Y]$ on that axis are
\begin{equation*}
	2(a_ic_jM_{ij}-a_jc_iM_{ji}),\qquad
	2(c_ib_jM_{ij}-c_jb_iM_{ji}).
\end{equation*}
Those of $[X,x]$ and $[Y,y]$ in the respective ideals are
$2(a_i-a_j)x_ix_j$ and $2(b_i-b_j)y_i y_j$.
Substituting in \eqref{eq:reg} and writing
$x_ix_jy_i y_j=M_{ij}M_{ji}$ gives the first two rows and
columns of $R_k$ together with the diagonal terms in \eqref{eq:raw}.
The second derivatives give its lower right block. In the linear term use
$E'=[A'x,Y]+[X,A'y]$. The cyclic sum is
\begin{equation*}
	8\sum_{\rm cyc}\big(C_i(b)M_{ij}B_k-C_i(a)M_{ji}A_k\big).
\end{equation*}
Adding the $P^a,P^b$ terms leaves this sum unchanged since
$M_{ij} B_k=M_{ik}B_j$ and $M_{ji}A_k=M_{ki}A_j$. These two
identities let us distribute the mixed terms among the three axes.

\subsection{Distributing the mixed terms}
Choose the two triples so that on the transverse axes the mixed
terms depend on $A_k,B_k$ only through $pA_k+B_k$. In the first
two rows of $R_k$ the third entry must then equal $p$ times the
fourth. For $k=2,3$ this amounts to
\begin{equation}\label{eq:triples}
	\begin{aligned}
		P_2^a&=p(P_1^b+C_1(b)), & P_3^a&=pP_1^b-C_3(a),\\
		P_2^b&=(P_1^a+C_1(a))/p, & P_3^b&=P_1^a/p-C_3(b).
	\end{aligned}
\end{equation}
For the two free entries set
\begin{equation*}
	F(w)=\frac{w(22+16t^2)+(w-1)^2(5+2t^2)+56t^2}{32tH^2}
\end{equation*}
and take
\begin{equation}\label{eq:calibration}
	P_1^a=-C_1(a)/2-F(p),\qquad P_1^b=-C_1(b)/2-F(1/p).
\end{equation}

\subsection{Two scalar polynomials}
\begin{proof}[Proof of \autoref{lem:mixed}]
	Let $a_-=(1,-1,0,0)\tr$, $a_+=(1,1,0,0)\tr$. Subtract the
	angular term in \eqref{eq:strong} by setting
	\begin{equation*}
		\widehat R_k=R_k-
		\frac{a_-a_-\tr+u^2a_+a_+\tr}{32(1-u^2)^2}.
	\end{equation*}
	At $(t,u)=(1/2,1/4)$ all leading principal minors of each $\widehat R_k$
	exceed $2$. On the connected rectangle $(0,3/4]\times(0,1/4]$
	it therefore suffices to show that no eigenvalue vanishes.

	Reflection interchanges the transverse axes. By \eqref{eq:entries},
	\eqref{eq:triples} and \eqref{eq:calibration},
	$\det\widehat R_3(t,u)=\det\widehat R_2(-t,u)$.
	Their product is even in $t$, as is $\det\widehat R_1$. Put
	\begin{equation*}
		z=(4t/3)^2,\quad v=15\eta/2-1,\qquad u^2=(1+v)/(31+v).
	\end{equation*}
	We have $0<z\le1$ and $-1<v\le1$. Clearing the poles gives
	\begin{equation*}
		\Delta_1=\frac{t^4H^{12}}{16u^4}\det\widehat R_1,\qquad
		\Delta_{23}=\frac{t^8H^{18}}{256u^8}\det\widehat R_2\det\widehat R_3 .
	\end{equation*}
	These are polynomials in $(z,v)$ of degrees $(18,6)$ and $(32,12)$,
	respectively. To check the cancellation, multiply each matrix by
	$t^4H^4(1-u^2)^2$ before taking its determinant. With $h_1=1$
	and $h_k=r_k^4(2-r_k)^2$ for $k=2,3$, divide the result by
	$16u^4t^{12}H^4h_k(1-u^2)^2$ to get a polynomial $D_k$ in $t,u$.
	Since $h_2h_3=H^6$, we obtain $\Delta_1=D_1/(1-u^2)^6$ and
	$\Delta_{23}=D_2D_3/(1-u^2)^{12}$. For the respective exponents $d=6,12$, a monomial $t^{2i}u^{2b}$
	in the numerator contributes $(9z/16)^i(1+v)^b(31+v)^{d-b}/30^d$.

	For either polynomial $\Delta$ of degrees $(n,d)$ put
	\begin{equation*}
		b_{jh}=\sum_{i=0}^j\frac{\binom ji}{\binom ni}[z^iv^h]\Delta,
		\qquad L_j=b_{j0}-\sum_{h=1}^d |b_{jh}|.
	\end{equation*}
	Expanding $z^i(z+(1-z))^{n-i}$ by the binomial theorem gives
	\begin{equation*}
		\Delta(z,v)=\sum_{j=0}^n\binom nj z^j(1-z)^{n-j}\sum_{h=0}^d b_{jh}v^h .
	\end{equation*}
	The weights are nonnegative and add up to one. Since $|v|\le1$,
	the inner sum is at least $L_j$. Thus $\Delta\ge\min_j L_j$.
	The resulting rational bounds are as follows.
	\begin{equation*}
		\begin{array}{c|rcr}
		& n+1 & j\text{ at the minimum} & \lfloor 10^6\min_j L_j\rfloor\\\hline
		\Delta_1&19&18&62955\\
		\Delta_{23}&33&0&7751
		\end{array}
	\end{equation*}
	The companion script \texttt{verify\_Pkv6.py} checks \eqref{eq:major}
	and \eqref{eq:raw} against \eqref{eq:reg} symbolically and verifies
	the leading principal minors at the indicated point, the polynomial
	cancellations and all $52$ bounds using exact arithmetic.

	Thus $\widehat R_k>0$ on the stated domain. Its last two coordinates
	give $2S_k''>0$. Summing the three bounds proves \eqref{eq:strong}.
\end{proof}

\sub{AI disclosure}
This paper grew out of extensive discussions with AI.
The initial approach, suggested by AI, was based on a
perturbation argument for $P_k$. Through further discussions,
we developed the direct construction on the two disk bundles
presented in this paper. We subsequently realized that the
construction applies directly to $H_m$, thereby yielding
positively curved metrics on both $P_k$ and $Q_k$.
AI also assisted in drafting the manuscript, checking
calculations, and writing the verification code.
The authors take full responsibility for the correctness
of the mathematical arguments and computations and for the
entire content of the paper.

\printbibliography

\end{document}